\documentclass[12pt]{article}
\usepackage{amssymb,amsthm,amsmath,latexsym}
\usepackage{url}
\usepackage{color}
\usepackage{lscape}
\usepackage{longtable}
\usepackage{mathtools}
\usepackage{enumitem}
\usepackage{graphicx}
\newtheorem{thm}{Theorem}

\newtheorem{cor}[thm]{Corollary}
\theoremstyle{remark}

\newcommand{\FF}{\mathbb{F}}

\newcommand{\cD}{\mathcal{D}}

\newcommand{\cB}{\mathcal{B}}

\newcommand{\0}{\mathbf{0}}
\newcommand{\1}{\mathbf{1}}

\DeclareMathOperator{\Aut}{Aut}

\allowdisplaybreaks

\begin{document}

\title{Mutually disjoint Steiner systems $S(5, 8, 24)$ and
$5$-$(24,12,48)$ designs, II}

\author{
Makoto Araya\thanks{Department of Computer Science,
Shizuoka University,
Hamamatsu 432--8011, Japan.
email: \protect\url{araya@inf.shizuoka.ac.jp}
}
and
Masaaki Harada\thanks{
Research Center for Pure and Applied Mathematics,
Graduate School of Information Sciences,
Tohoku University, Sendai 980--8579, Japan.
email: \protect\url{mharada@tohoku.ac.jp}
}
}

\maketitle

\begin{abstract}
Using the supports of codewords of weights $8$ and $12$ in the binary 
extended Golay code, we construct $100$ mutually disjoint
Steiner systems $S(5,8,24)$ and $39$ mutually disjoint
$5$-$(24,12,48)$ designs. 
The second construction yields the first examples of simple
$5$-$(24,12,6m)$ designs for 
$m=288$, $296$, $304$ and $312$.
\end{abstract}


\section{Introduction}

A \emph{$t$-$(v,k,\lambda)$ design} is a pair $\cD=(X,\cB)$,
where $X$ is a set of $v$ \emph{points} and $\cB$ is a collection
of $k$-subsets of $X$, called \emph{blocks}, such that every
$t$-subset of $X$ is contained in exactly $\lambda$ blocks.
A design with no repeated block is called \emph{simple}.
All designs in this note are simple.
A \emph{Steiner system} $S(t,k,v)$ is a $t$-$(v,k,1)$ design.
Two $t$-$(v,k,\lambda)$ designs with the same point set are said
to be \emph{disjoint} if they have no blocks in common.
More generally, designs with the same point set are said to be
\emph{mutually disjoint} if any two of them have no blocks in common.
Two designs are \emph{isomorphic} if there is a bijection between
their point sets that maps the block set of one onto the block set
of the other. 
The \emph{automorphism group} $\Aut(\cD)$ of a design
$\cD$ is the group of all permutations of its point set that preserve
its block set.

The supports of the codewords of weights $8$ and $12$ in the
binary extended Golay $[24,12,8]$ code form the block sets of
a Steiner system $S(5,8,24)$ and a $5$-$(24,12,48)$ design,
respectively. The Steiner system $S(5,8,24)$ is unique up to
isomorphism~\cite{Witt}. The latter design is, up to isomorphism,
the unique $5$-$(24,12,48)$ design in which any two distinct
blocks intersect in an even number of points~\cite{Tonchev}.
Kramer and Magliveras~\cite{KM74} constructed $9$ mutually
disjoint Steiner systems $S(5,8,24)$ by permuting the points of
a fixed system. 
This lower bound was raised to $15$~\cite{Araya03}.
Jimbo and Shiromoto~\cite{JS09} constructed $22$ mutually disjoint
Steiner systems $S(5,8,24)$ and two disjoint $5$-$(24,12,48)$
designs. 
Thereafter, these numbers were increased to $50$ and $35$,
respectively~\cite{AH}.

The aim of this note is to establish the following:

\begin{thm}\label{main}
\begin{enumerate}
\item
There exist at least $100$ mutually disjoint Steiner systems 
$S(5,8,24)$.
\item
There exist at least $39$ mutually disjoint $5$-$(24,12,48)$ designs.
\end{enumerate}
\end{thm}

As in~\cite{AH}, the union of the block sets of any $s$ of the $39$ designs in Theorem~\ref{main}~(ii) gives a simple $5$-$(24,12,48s)$ design.
Taking $s=36,37,38,39$ gives the following:

\begin{cor}
There exists a simple $5$-$(24,12,6m)$ design for 
\[
m\in\{288, 296, 304, 312\}.
\]
\end{cor}

None of these four parameter sets is listed in~\cite[Table~4.46]{Handbook-4}. 
To the best of our knowledge, no construction
of a simple $5$-design with any of these parameter sets has been
published since~\cite{Handbook-4}.

All computer calculations in this note were done using programs in
\textsc{Magma}~\cite{Magma}.

\section{Two $5$-designs from the binary extended Golay code}
\label{Sec:2}

Let $A$ be the $23\times 23$ circulant matrix with the following first row:
\[
  (1,1,0,0,0,1,1,1,0,1,0,1,0,0,0,0,0,0,0,0,0,0,0).
\]
Each subsequent row is obtained from the preceding row by a cyclic
shift of one position to the right.
Let $R$ consist of the first $12$ rows of $A$, and let $G$ be
the $12\times24$ matrix obtained by appending a column of ones
to $R$:
\[
G=
\left(
\begin{array}{cccc}
 &    & & 1\\
 & R & & \vdots \\
 &    &&  1\\
\end{array}
\right).
\]
The binary extended Golay code $G_{24}$ consists of all linear
combinations of the rows of $G$ over the finite field of order $2$.
Let $\cB_8$ and $\cB_{12}$ be the sets of supports of the codewords of weights $8$
and $12$ in $G_{24}$, respectively.
Let $X_{24}=\{1,2,\ldots,24\}$. 
Then $\cD_8=(X_{24},\cB_8)$ is a Steiner system $S(5,8,24)$,
and $\cD_{12}=(X_{24},\cB_{12})$ is a $5$-$(24,12,48)$ design.

For a permutation $\sigma$ of $X_{24}$, let
\[
\cB_8^\sigma=\{B^\sigma\mid B\in\cB_8\} \text{ and }
\cB_{12}^\sigma=\{B^\sigma\mid B\in\cB_{12}\},
\]
where
\[
  B^\sigma=\{x^\sigma\mid x\in B\}.
\]
Following~\cite{Araya03} and~\cite{KM74}, for each $k\in\{8,12\}$
we aim to find a family of permutations for which the images of
$\cB_k$ are pairwise disjoint.

Let $S_{24}$ denote the symmetric group on $X_{24}$.
It is known that
\[
  \Aut(\cD_8)=\Aut(\cD_{12})=M_{24},
\]
where $M_{24}$ is the Mathieu group of degree $24$ acting on $X_{24}$.
Thus, for $k\in\{8,12\}$ and
$\alpha,\beta\in S_{24}$, we have
\[
  \cB_k^\alpha=\cB_k^\beta
  \Longleftrightarrow
  \alpha\beta^{-1}\in M_{24}
  \Longleftrightarrow
  M_{24}\alpha=M_{24}\beta.
\]
Hence, it suffices to consider one representative from each right
coset of $M_{24}$ in $S_{24}$.

\section{Mutually disjoint Steiner systems $S(5,8,24)$}

In this section, we describe how $100$ mutually disjoint 
Steiner systems $S(5,8,24)$ were constructed.

\subsection{Construction of $100$ Steiner systems $S(5,8,24)$}

Let $\FF_7=\{0,1,\ldots,6\}$ denote the finite field of order $7$.
For each nonzero column vector $v\in\FF_7^2$, let $[v]=\{v,-v\}$.
Since each class contains two vectors, there are $(7^2-1)/2=24$
such classes. We identify each point $i\in X_{24}$ with the class
$[v_i]$, where the representatives $v_i$ are given in
Table~\ref{Tab:vi}.
Let $\operatorname{SL}_2(7)$ denote the group of all $2\times 2$
matrices over $\FF_7$ with determinant $1$.
For $M\in\operatorname{SL}_2(7)$, define the permutation
$\sigma_M$ of $X_{24}$ by
\[
  i^{\sigma_M}=j \Longleftrightarrow [M^{-1}v_i]=[v_j].
\]
Define $\varphi\colon \operatorname{SL}_2(7)\to S_{24}$ by
$\varphi(M)=\sigma_M$. For $M,N\in\operatorname{SL}_2(7)$, the
identity $N^{-1}M^{-1}=(MN)^{-1}$ gives
\[
  i^{\sigma_M\sigma_N}=(i^{\sigma_M})^{\sigma_N}=i^{\sigma_{MN}}
\]
for every point $i\in X_{24}$.
Thus, we have $\varphi(MN)=\sigma_{MN}=\sigma_M\sigma_N
=\varphi(M)\varphi(N)$,
so  $\varphi$ is a group homomorphism.
If $M\in\ker\varphi$, then $M$ fixes each class $[v]$. 
In particular, $M$ fixes the classes $[v_3]$ and $[v_{12}]$.  Hence, we have
\[
  Mv_3=\varepsilon_1 v_3 \text{ and }
  Mv_{12}=\varepsilon_2 v_{12}
\]
for some $\varepsilon_1,\varepsilon_2\in\{1,-1\}$.
Since $v_3$ and $v_{12}$ form the standard basis of $\FF_7^2$
and $\det M=1$, the two signs agree.  This gives $M=\pm I$.
Conversely, both $I$ and $-I$ fix every
class $[v]$. Thus, we have $\ker\varphi=\{I,-I\}$.
Therefore, $H=\varphi(\operatorname{SL}_2(7))$ is isomorphic to the
projective special linear group
\[
  \operatorname{PSL}_2(7)
  =\operatorname{SL}_2(7)/\{I,-I\}.
\]
In particular, $H$ has order $|\operatorname{PSL}_2(7)|=168$.

\begin{table}[thb]
\caption{Vectors $v_i$}
\label{Tab:vi}
\centering
\medskip
{\small
\begin{tabular}{c|cccccccc}
\noalign{\hrule height1pt}
$i$ & 1 & 2 & 3 & 4 & 5 & 6 & 7 & 8 \\ \hline
$v_i$
 & $\begin{pmatrix}2\\6\end{pmatrix}$
 & $\begin{pmatrix}0\\3\end{pmatrix}$
 & $\begin{pmatrix}1\\0\end{pmatrix}$
 & $\begin{pmatrix}3\\2\end{pmatrix}$
 & $\begin{pmatrix}1\\3\end{pmatrix}$
 & $\begin{pmatrix}1\\2\end{pmatrix}$
 & $\begin{pmatrix}3\\5\end{pmatrix}$
 & $\begin{pmatrix}3\\6\end{pmatrix}$ \\ \hline
$i$ & 9 & 10 & 11 & 12 & 13 & 14 & 15 & 16 \\ \hline
$v_i$
 & $\begin{pmatrix}2\\1\end{pmatrix}$
 & $\begin{pmatrix}3\\1\end{pmatrix}$
 & $\begin{pmatrix}2\\0\end{pmatrix}$
 & $\begin{pmatrix}0\\1\end{pmatrix}$
 & $\begin{pmatrix}1\\4\end{pmatrix}$
 & $\begin{pmatrix}2\\4\end{pmatrix}$
 & $\begin{pmatrix}1\\6\end{pmatrix}$
 & $\begin{pmatrix}3\\0\end{pmatrix}$ \\ \hline
$i$ & 17 & 18 & 19 & 20 & 21 & 22 & 23 & 24 \\ \hline
$v_i$
 & $\begin{pmatrix}2\\5\end{pmatrix}$
 & $\begin{pmatrix}2\\3\end{pmatrix}$
 & $\begin{pmatrix}1\\1\end{pmatrix}$
 & $\begin{pmatrix}3\\3\end{pmatrix}$
 & $\begin{pmatrix}2\\2\end{pmatrix}$
 & $\begin{pmatrix}0\\2\end{pmatrix}$
 & $\begin{pmatrix}1\\5\end{pmatrix}$
 & $\begin{pmatrix}3\\4\end{pmatrix}$ \\
\noalign{\hrule height1pt}
\end{tabular}
}
\end{table}

\begin{table}[htbp]
\caption{Permutations $p_1,p_2,\ldots,p_5$}
\label{Tab:pi}
\centering
\medskip
{\small
\begin{tabular}{c|l}
\noalign{\hrule height1pt}
$i$ & \multicolumn{1}{c}{$p_i$} \\ \hline
1 & $(1,6)(2,16)(3,12)(4,14)(5,8)(7,18)(9,23)(10,13)(11,22)(15,19)(17,21)(20,24)$ \\
2 & $(1,14,4,10,6,24,19,15,17,9)(2,3)(5,20,23,7,18)(8,21)(11,12)(16,22)$ \\
3 & $(1,20,4,7,10,8,23,6,18,19,17,13,24,9,15,14,5,21)(2,3)(11,12)(16,22)$ \\
4 & $(1,4,14,21,24,18,7,13,23,15,19,8)(2,16)(3,12)(5,17)(6,9)(11,22)$ \\
5 & $(2,3,22,16,12,11)(4,6,10,7,18,9,17,19,15,20,5,14)(8,21)(23,24)$ \\
\noalign{\hrule height1pt}
\end{tabular}
}
\end{table}

Let $p_1,p_2,\ldots,p_5$ be the permutations given in
Table~\ref{Tab:pi}. For each $i=1,2,\ldots,5$, let $\mathcal O_i$
be the $H$-orbit of $\cB_8^{p_i}$. With our convention
$x^{p_i h}=(x^{p_i})^h$, we have
\[
  \mathcal O_i=\{\cB_8^{p_i h}\mid h\in H\}.
\]

For each $i$, we computed the order of the stabilizer of
$\cB_8^{p_i}$ in $H$ by counting the elements $h\in H$ satisfying
$\cB_8^{p_i h}=\cB_8^{p_i}$. For $i=1,2,\ldots,5$,
the stabilizer orders are $3, 6, 21, 24, 168$, respectively.
Since $|H|=168$, we have
\[
  |\mathcal O_i|=
  \begin{cases}
    56 & \text{if } i=1,\\
    28 & \text{if } i=2,\\
     8 & \text{if } i=3,\\
     7 & \text{if } i=4,\\
     1 & \text{if } i=5.
  \end{cases}
\]
In particular, $\cB_8^{p_5}$ is fixed by every element of $H$.
Since the $5$ orbits have different lengths, they are distinct. Hence, we have
\[
  \left|\bigcup_{i=1}^{5}\mathcal O_i\right|
  =56+28+8+7+1=100.
\]
We next show that these $100$ Steiner systems are mutually disjoint.

\subsection{A criterion for disjointness}

Let $\mathcal U$ be the union of the block sets of the $100$
Steiner systems constructed above.
By the definition of the five orbits $\mathcal O_1,\mathcal O_2,\ldots,\mathcal O_5$,
we have
\[
  \mathcal U
  =\bigcup_{i=1}^{5}\bigcup_{h\in H}\cB_8^{p_i h}.
\]
For each $i$, the Steiner systems in $\mathcal O_i$ together contain
precisely the $H$-images of the blocks in $\cB_8^{p_i}$.
Thus, $\mathcal U$ is the union of the block orbits that meet at
least one of the $5$ representatives $\cB_8^{p_i}$.

Fix $i$ and let $T$ be an $H$-orbit on the $8$-subsets of $X_{24}$.
Thus, we have $T=\{B^h\mid h\in H\}$ for any block $B\in T$.
Since each $h\in H$ maps $T$ onto itself, it maps the blocks in
$\cB_8^{p_i}\cap T$ bijectively onto those in $\cB_8^{p_i h}\cap T$.
Hence, every member of $\mathcal O_i$ contains exactly
$|\cB_8^{p_i}\cap T|$ blocks from $T$.

Now let $B,B'\in T$ and choose $h\in H$ such that $B^h=B'$.
Since $h$ permutes the Steiner systems in $\mathcal O_i$ and $B^h=B'$,
the map $\mathcal D\mapsto\mathcal D^h$ sends each system containing
$B$ to one containing $B'$. 
Since its inverse is induced by $h^{-1}$,
this correspondence is a bijection. Thus, every block in $T$
occurs in the same number of Steiner systems in $\mathcal O_i$.
To find this number, we count the elements of the following set:
\[
  \{(\mathcal D,B)\mid \mathcal D\in\mathcal O_i,\;
                       B\in\mathcal D\cap T\}
\]
in two ways. First, we count by the Steiner system $\mathcal D$.
Since each member of $\mathcal O_i$ contains $|\cB_8^{p_i}\cap T|$
blocks from $T$, the number of pairs is
\[
  \sum_{\mathcal D\in\mathcal O_i}|\mathcal D\cap T|
  =|\mathcal O_i|\,|\cB_8^{p_i}\cap T|.
\]
Next, we count by the block $B$. There are $|T|$ choices for $B$,
and the bijection above shows that each occurs in the same number
of members of $\mathcal O_i$. Thus, for any fixed $B\in T$, the
number of pairs is $|T|$ times the number of members containing $B$.
Equating the two counts gives
\[
  \bigl|\{\mathcal D\in\mathcal O_i\mid B\in\mathcal D\}\bigr|
  =\frac{|\mathcal O_i|\,|\cB_8^{p_i}\cap T|}{|T|}.
\]
If $T$ meets $\cB_8^{p_i}$, then this number is positive. Therefore, the Steiner systems in
$\mathcal O_i$ are mutually disjoint if and only if
\begin{equation}\label{eq:orbit-disjointness}
  |\mathcal O_i|\,|\cB_8^{p_i}\cap T|=|T|
\end{equation}
for every block orbit $T$ meeting $\cB_8^{p_i}$. In that case, each
block of such a $T$ occurs in exactly one member of $\mathcal O_i$.
For $i\ne j$, a block occurs both in a member of $\mathcal O_i$ and
in a member of $\mathcal O_j$ if and only if its block orbit meets
both $\cB_8^{p_i}$ and $\cB_8^{p_j}$.

\subsection{Disjointness of the $100$ Steiner systems $S(5,8,24)$}

For each of the $759$ blocks in each representative, we formed its
images under the $168$ elements of $H$ and wrote each image as the
increasing $8$-tuple of its points. The number of distinct $8$-tuples
is the size of the block orbit $T$.
We used the lexicographically least of these $8$-tuples
as the identifier of the block orbit $T$.
Two blocks have the same identifier
if and only if they lie in the same orbit, since orbits with a common
$8$-tuple coincide. Thus, the number of blocks in $\cB_8^{p_i}$ with a
given identifier is $|\cB_8^{p_i}\cap T|$. For each $i$, we used
these counts to verify that \eqref{eq:orbit-disjointness} holds for
every block orbit $T$ meeting $\cB_8^{p_i}$. 
Hence,  no two of the $56$ Steiner systems in
$\mathcal O_1$ share a block. The same conclusion holds separately
for the $28$ Steiner systems in $\mathcal O_2$, the $8$ in $\mathcal O_3$,
and the $7$ in $\mathcal O_4$. The orbit $\mathcal O_5$ consists
of a single Steiner system $S(5,8,24)$.

For each $i=1,2,\ldots,5$, we formed the set of identifiers of
the $H$-orbits on $8$-subsets that contain at least one block
of $\cB_8^{p_i}$.
We verified that the five sets obtained in this way are pairwise disjoint.
We verified that the $5$ sets obtained in this way are pairwise disjoint.
Suppose that a block $B$ occurs in a member of $\mathcal O_i$
and in a member of $\mathcal O_j$, where $i\ne j$.
Let $T$ be the $H$-orbit of $B$. Since each of the two Steiner
systems is an $H$-image of its representative, we have
\[
  T\cap\cB_8^{p_i}\ne\emptyset
  \text{ and }
  T\cap\cB_8^{p_j}\ne\emptyset.
\]
Hence, the identifier of $T$ belongs to both the $i$th and the
$j$th sets.
This contradicts the fact that these two sets are disjoint.
Therefore, no two Steiner systems belonging to different orbits share a block.
Together with the disjointness within each orbit, this shows that all
$100$ Steiner systems are mutually disjoint.
This completes the proof of Theorem~\ref{main}~(i).

\subsection{Explicit permutations and further checks}

As a check on the total number of blocks, we summed the sizes of
the $470$ distinct block orbits that meet at least one of the five
representatives and we obtained
\[
  |\mathcal U|
  =2\cdot21+2\cdot24+3\cdot42+25\cdot84+438\cdot168
  =75900=100\cdot759.
\]

As an independent check, we applied each of the $100$ permutations
$q_j$ in Table~\ref{Tab:perms100} to the $759$ blocks of $\cB_8$.
The permutations are listed in the order of the five orbits of Steiner systems
$\mathcal O_1,\mathcal O_2,\ldots,\mathcal O_5$.
For each resulting block set $\cB_8^{q_j}$, we enumerated the
$\binom{8}{5}=56$ $5$-element subsets of each block and verified
that each of the $\binom{24}{5}=42504$ $5$-element subsets of
$X_{24}$ occurred exactly once. Taking the union of these $100$ block sets, we obtained
\[
  \left|\bigcup_{j=1}^{100}\cB_8^{q_j}\right|=75900,
\]
in agreement with the orbit count.

We tried to enlarge this family by removing some of the $100$ Steiner systems $S(5,8,24)$
and adding permutation images of $\cB_8$ that were disjoint from one
another and from each of the remaining systems.
This search did not yield more than $100$ mutually disjoint Steiner systems $S(5,8,24)$.

\section{Mutually disjoint $5$-$(24, 12, 48)$ designs}

In this section, we describe how $39$ mutually disjoint 
$5$-$(24, 12, 48)$ designs were constructed.

Table~\ref{Tab:perms39} lists the permutations
$\pi_2,\pi_{12},\pi_{23},\pi_{24},\ldots,\pi_{39}$ of $X_{24}$.
Let $\rho=\pi_2$. The full list of $39$ permutations is determined by
\[
  \pi_{1+j}=\rho^j
  \text{ and }
  \pi_{12+j}=\pi_{12}\rho^j
\]
for  $j=0,1,\ldots,10$.
For $i=1,2,\ldots,39$, let
\[
  \mathcal F_i=\cB_{12}^{\pi_i}.
\]
Since $\pi_1$ is the identity, the first $5$-$(24, 12, 48)$ design is 
$\cD_{12}=(X_{24},\cB_{12})$.
The generator matrix in
Section~\ref{Sec:2} and the permutations $\pi_1,\pi_2,\ldots,\pi_{39}$ defined above
determine all the blocks of the $39$ $5$-$(24, 12, 48)$ designs.

\begin{table}[htb]
\caption{Permutations $\pi_2,\pi_{12},\pi_{23},\ldots,\pi_{39}$}
\label{Tab:perms39}
\centering
\medskip
{\small
\renewcommand{\arraystretch}{0.94}
\begin{tabular}{c|l}
\noalign{\hrule height1pt}
$i$ & \multicolumn{1}{c}{$\pi_i$} \\ \hline
2 & $(1,14,20,4,18,3,8,23,7,24,12)(2,5,21,6,16,13,22,10,17,11,9)$ \\
12 & $(1,8,23,2,22,18,14,4,11,5,3,21)(6,10,24,13,15,9,16,12,19,7,17)$ \\ \hline
23 & $(1,18,11,21,20,6,14,13,5,7,4,23,12,15,9,17)(2,3,8,10,24,19)(16,22)$ \\
24 & $(1,6,17,22,23,16)(2,13,14,24,19,12,15,7,5)(3,10,21,9,18,8,20)(4,11)$ \\ \hline
25 & $(1,22,6,23,8,18,13,20,19,14,7)(2,15,5,21,12,11,3,17,24,4,9,16,10)$ \\
26 & $(1,2,11,17,6,22,24)(3,9,20,19,18,4,21,10,16,8,12,14,7,15)(13,23)$ \\
27 & $(1,2,6,20,22,7,3,21,14,5,17,4,13,10,9,18,11,12,24,23,15,8,19)$ \\
28 & $(1,13,9,5,2,6,12,14,11)(3,22,19,24,7,8,23)(4,17,15)(10,21,18,16,20)$ \\
29 & $(1,9,18,14,19)(2,6,22,8,7,17,13,24,12,3,11,20,4)(10,21)(16,23)$ \\
30 & $(1,13,14,12)(2,21,18,11,17,15,19,22,6,4,16,8,20)(3,10,5,9,7,23)$ \\
31 & $(1,2,5,16,4,21,20,23,22,24,15,7,17,10,13,8,19,12,14,18)(3,6,11,9)$ \\
32 & $(1,11,16,17,7,20,19,4,9,2,13,22)(3,10,15,21)(6,24,12,18,14)(8,23)$ \\
33 & $(1,13,24,7)(2,15,14,19,20,11,16,21,23,4,10,9,12,5,17,18)(3,6,8)$ \\
34 & $(1,10,6,7,14,16,4,5,23,12,19,24,18,13,20,8,3,11,17,15,22,9,21)$ \\
35 & $(1,21,2,6,17,9,23,10,13,12,8,3,16,14,20,24,4,22,7,5,11,18)$ \\
36 & $(1,10,21,16,3,9,14,15,8,4,17,5,11,18,19,12,24,23,2,22)(7,13,20)$ \\
37 & $(1,17,6,16)(2,10)(3,9,19,12,23,21,13,14,8)(4,11)(7,15)(18,22,20)$ \\
38 & $(1,13,7,23,2,10,9,24,8,16,19)(3,22,18,12,15,20,4,17,21,6,5,11)$ \\
39 & $(1,5,16,13,22,12,8,11,18,4,21,14,6)(2,9,19,10,24,20,23,15)(3,17,7)$ \\
\noalign{\hrule height1pt}
\end{tabular}
}
\end{table}

We constructed the first $24$ 
mutually disjoint $5$-$(24, 12, 48)$ designs
as a union of orbits under a
cyclic group.   Then we extended this family to $39$ mutually disjoint
$5$-$(24, 12, 48)$ designs.
The use of a permutation of order $11$ is motivated by the
construction of mutually disjoint Steiner systems $S(5,8,24)$
by Jimbo and Shiromoto~\cite{JS09}.
The permutation $\rho$ has order $11$ and fixes
precisely the points $15$ and $19$. Under $\langle\rho\rangle$,
the first $24$ designs form two orbits of length $11$ and two
orbits of length $1$. 
For $j=0,1,\ldots,10$, we have
\[
  \mathcal F_{1+j}=\mathcal F_1^{\rho^j}\text{ and }
  \mathcal F_{12+j}=\mathcal F_{12}^{\rho^j}.
\]
The remaining two block sets $\mathcal F_{23}$ and $\mathcal F_{24}$
are each fixed by $\rho$.
Using $\pi_1,\pi_2,\ldots,\pi_{24}$, we verified that
\[
  \left|\bigcup_{i=1}^{24}\mathcal F_i\right|
  =61824=24\cdot 2576.
\]
Since each $\mathcal F_i$ contains $2576$ blocks, the first $24$
designs are mutually disjoint.

To extend the initial family of $24$ designs, we searched for
additional images of $\cB_{12}$. Since the binary extended Golay code
$G_{24}$ contains the all-ones
vector, the blocks of $\cB_{12}$ occur in complementary pairs
$\{B,X_{24}\setminus B\}$. 
Since the same holds for every image of $\cB_{12}$,
two such designs share a block if and only if they share a
complementary pair.
We fixed a complementary pair in $\cB_{12}$ and we searched for
permutations mapping it to a pair unused by the first $24$ designs.
We first assigned images to the points of one block of the fixed
pair.  Then we completed the permutation on the complementary block.
We also included the images of the resulting candidates under
$\langle\rho\rangle$.

We formed a graph whose vertices were the candidate designs disjoint
from all of the first $24$ designs. Two distinct vertices were adjacent
if and only if the corresponding designs shared no complementary pair.
We found a clique of size $15$ whose vertices represent the designs
with block sets $\mathcal F_{25}$, $\mathcal F_{26},\ldots,\mathcal F_{39}$.
For each $i=25,26,\ldots,39$, we verified that the $11$ block sets
$\mathcal F_i^{\rho^j}$ $(j=0,1,\ldots,10)$ are distinct.
Since $\rho$ has order $11$, they form the entire
$\langle\rho\rangle$-orbit of $\mathcal F_i$.
We also verified that 
\[
\mathcal F_i^{\rho^j}\ne\mathcal F_k
\]
for all $25\le i<k\le39$ and $j=0,1,\ldots,10$.
Thus, the $15$ additional designs represent $15$ distinct
$\langle\rho\rangle$-orbits of length $11$.

Finally, using $\pi_1,\pi_2,\ldots,\pi_{39}$, we verified that
\[
\mathcal F_i\cap\mathcal F_j=\emptyset
\]
for all
$\binom{39}{2}=741$ pairs with $i<j$. 
Therefore, the $39$ designs are
mutually disjoint. 
This completes the proof of Theorem~\ref{main}~(ii).

We conclude with a brief remark on our attempts to enlarge the family
of $39$ mutually disjoint $5$-$(24,12,48)$ designs.
We found four candidate families of size $40$, each with exactly one
complementary pair of blocks shared by two designs.
Further attempts to eliminate this overlap by replacing some members
of these families did not yield $40$ mutually disjoint designs.

\bigskip
\noindent
\textbf{Acknowledgments.}
This work was supported by JSPS KAKENHI Grant Numbers 23K25784 and
25K21995.

\bigskip
\noindent
\textbf{Declaration of Generative AI Use.}
The authors used OpenAI's ChatGPT (GPT-6 Astra) to assist 
in preparing this paper in November and December 2026.
The authors independently verified all mathematical arguments
and computational results.

\bigskip
\noindent
\textbf{Conflict of Interest.}
The authors declare no conflict of interest.

\bigskip
\noindent
\textbf{Data Availability Statement.}
All data needed to reproduce the two constructions
are included in this paper.


\begingroup
\small
\thinmuskip=2mu\relax
\setlength{\tabcolsep}{2pt}
\renewcommand{\arraystretch}{0.98}
\begin{longtable}{@{}c|l@{}}
\caption{Permutations for the $100$ Steiner systems $S(5,8,24)$}
\label{Tab:perms100}\\[4pt]
\noalign{\hrule height1pt}
$j$ & \multicolumn{1}{c}{$q_j$}\\ \hline
\endfirsthead
\multicolumn{2}{c}{Table~\thetable\ (continued)}\\[4pt]
\noalign{\hrule height1pt}
$j$ & \multicolumn{1}{c}{$q_j$}\\ \hline
\endhead
\hline
\endfoot
\noalign{\hrule height1pt}
\endlastfoot
1 & $\mathrm{id}$ \\
2 & $(1,9,18,17,11,21,14)(3,19,6,5,13,23,15)(4,7,10,24,16,20,8)$ \\
3 & $(1,18,11,14,9,17,21)(3,6,13,15,19,5,23)(4,10,16,8,7,24,20)$ \\
4 & $(1,17,14,18,21,9,11)(3,5,15,6,23,19,13)(4,24,8,10,20,7,16)$ \\
5 & $(1,11,9,21,18,14,17)(3,13,19,23,6,15,5)(4,16,7,20,10,8,24)$ \\
6 & $(1,21,17,9,14,11,18)(3,23,5,19,15,13,6)(4,20,24,7,8,16,10)$ \\
7 & $(1,14,21,11,17,18,9)(3,15,23,13,5,6,19)(4,8,20,16,24,10,7)$ \\
8 & $(1,6)(2,16)(3,12)(4,14)(5,8)(7,18)(9,23)(10,13)(11,22)(15,19)(17,21)(20,24)$ \\
9 & $(1,5,4)(2,20,16)(3,12,19)(6,9,15)(7,17,14)(8,13,24)(10,23,18)(11,22,21)$ \\
10 & $(1,13,16,2,8,23,17)(3,12,6,18,24,4,9)(5,7,11,22,14,10,15)$ \\
11 & $(1,23,11,22)(2,4,18,16)(3,12,5,10)(6,17,9,19)(7,21,14,24)(8,15,13,20)$ \\
12 & $(1,15,23,21)(2,7,14,16)(3,12,13,8)(4,17,18,20)(5,24,10,19)(6,11,22,9)$ \\
13 & $(1,3,12,23,14,20,7)(2,10,6,21,9,5,16)(4,11,22,18,8,19,13)$ \\
14 & $(1,19,23)(2,24,16)(3,12,15)(4,21,18)(5,20,10)(6,14,8)(7,9,13)(11,22,17)$ \\
15 & $(1,4,5)(2,16,20)(3,19,12)(6,15,9)(7,14,17)(8,24,13)(10,18,23)(11,21,22)$ \\
16 & $(1,7)(2,20)(3,6)(4,13)(5,9)(8,16)(10,17)(11,14)(12,19)(15,18)(21,22)(23,24)$ \\
17 & $(1,10,11)(2,8,20)(3,5,18)(4,23,16)(6,19,12)(7,9,13)(14,21,22)(15,17,24)$ \\
18 & $(1,24,3,13,10,21,22)(2,4,15,11,9,23,20)(5,17,16,7,18,19,12)$ \\
19 & $(1,16,10,14)(2,7,17,20)(3,23,8,4)(5,11,18,6)(9,15,21,22)(12,13,24,19)$ \\
20 & $(1,20,2,10)(3,15,14,9)(4,19,12,23)(5,21,22,18)(6,13,16,24)(7,11,17,8)$ \\
21 & $(1,8,10,9,19,12,15)(2,24,5,14,18,13,20)(4,6,23,7,21,22,17)$ \\
22 & $(1,17,23,8,2,16,13)(3,9,4,24,18,6,12)(5,15,10,14,22,11,7)$ \\
23 & $(1,11,10)(2,20,8)(3,18,5)(4,16,23)(6,12,19)(7,13,9)(14,22,21)(15,24,17)$ \\
24 & $(1,21)(2,8)(3,17)(4,20)(5,19)(6,12)(7,23)(9,10)(11,24)(13,18)(14,22)(15,16)$ \\
25 & $(1,14,22)(2,4,8)(3,11,16)(5,6,12)(7,15,20)(9,24,21)(10,18,23)(13,17,19)$ \\
26 & $(2,7,3,21,18,15,8)(6,12,13,11,20,10,17)(9,16,19,23,24,14,22)$ \\
27 & $(1,9,20,24)(2,10,11,8)(3,14,22,18)(4,7,19,15)(5,13,21,17)(6,12,23,16)$ \\
28 & $(1,18,19,3)(2,24,9,8)(4,10,21,11)(5,23,20,16)(6,12,15,7)(13,14,22,17)$ \\
29 & $(1,22,11,23)(2,16,18,4)(3,10,5,12)(6,19,9,17)(7,24,14,21)(8,20,13,15)$ \\
30 & $(1,22,21,10,13,3,24)(2,20,23,9,11,15,4)(5,12,19,18,7,16,17)$ \\
31 & $(1,22,14)(2,8,4)(3,16,11)(5,12,6)(7,20,15)(9,21,24)(10,23,18)(13,19,17)$ \\
32 & $(1,22)(2,4)(3,20)(5,12)(6,13)(7,8)(9,14)(10,15)(11,19)(16,21)(17,23)(18,24)$ \\
33 & $(1,22,9)(2,7,4)(3,8,10)(5,12,13)(6,23,11)(14,18,16)(15,24,17)(19,21,20)$ \\
34 & $(1,22,18,20,6,15,16)(2,10,19,14,17,3,4)(5,12,23,21,8,24,11)$ \\
35 & $(1,22,17,19)(2,24,21,4)(3,7,10,6)(5,12,15,20)(8,16,9,18)(11,13,23,14)$ \\
36 & $(1,21,23,15)(2,16,14,7)(3,8,13,12)(4,20,18,17)(5,19,10,24)(6,9,22,11)$ \\
37 & $(1,14,10,16)(2,20,17,7)(3,4,8,23)(5,6,18,11)(9,22,21,15)(12,19,24,13)$ \\
38 & $(2,8,15,18,21,3,7)(6,17,10,20,11,13,12)(9,22,14,24,23,19,16)$ \\
39 & $(1,9,22)(2,4,7)(3,10,8)(5,13,12)(6,11,23)(14,16,18)(15,17,24)(19,20,21)$ \\
40 & $(1,18)(2,7)(3,24)(4,10)(5,23)(6,21)(8,19)(9,22)(11,15)(12,13)(14,20)(16,17)$ \\
41 & $(1,17,20)(2,10,7)(3,16,11)(4,24,19)(5,15,21)(6,14,8)(9,22,18)(12,23,13)$ \\
42 & $(1,11,19,7,2,24,6)(3,20,9,22,17,8,5)(4,16,21,13,12,15,14)$ \\
43 & $(1,7,20,14,23,12,3)(2,16,5,9,21,6,10)(4,13,19,8,18,22,11)$ \\
44 & $(1,10,2,20)(3,9,14,15)(4,23,12,19)(5,18,22,21)(6,24,16,13)(7,8,17,11)$ \\
45 & $(1,24,20,9)(2,8,11,10)(3,18,22,14)(4,15,19,7)(5,17,21,13)(6,16,23,12)$ \\
46 & $(1,16,15,6,20,18,22)(2,4,3,17,14,19,10)(5,11,24,8,21,23,12)$ \\
47 & $(1,20,17)(2,7,10)(3,11,16)(4,19,24)(5,21,15)(6,8,14)(9,18,22)(12,13,23)$ \\
48 & $(1,8)(2,10)(3,21)(4,6)(5,14)(7,24)(9,17)(11,20)(12,23)(13,15)(16,19)(18,22)$ \\
49 & $(1,4,5)(2,24,10)(3,14,13)(6,7,16)(8,9,11)(12,15,23)(17,18,22)(19,20,21)$ \\
50 & $(1,23,19)(2,16,24)(3,15,12)(4,18,21)(5,10,20)(6,8,14)(7,13,9)(11,17,22)$ \\
51 & $(1,15,12,19,9,10,8)(2,20,13,18,14,5,24)(4,17,22,21,7,23,6)$ \\
52 & $(1,3,19,18)(2,8,9,24)(4,11,21,10)(5,16,20,23)(6,7,15,12)(13,17,22,14)$ \\
53 & $(1,19,17,22)(2,4,21,24)(3,6,10,7)(5,20,15,12)(8,18,9,16)(11,14,23,13)$ \\
54 & $(1,6,24,2,7,19,11)(3,5,8,17,22,9,20)(4,14,15,12,13,21,16)$ \\
55 & $(1,5,4)(2,10,24)(3,13,14)(6,16,7)(8,11,9)(12,23,15)(17,22,18)(19,21,20)$ \\
56 & $(1,13)(2,24)(3,23)(4,9)(5,7)(6,20)(8,21)(10,16)(11,18)(12,15)(14,19)(17,22)$ \\ \hline
57 & $(1,4,13,10)(2,12,22)(3,16,11)(5,24,15,21)(6,20,9)(8,17,23,18)$ \\
58 & $(1,7,10,9,5,16,21,13,24,3,20,18,4,23,17,15,14)(2,12,22)(6,8,11,19)$ \\
59 & $(1,10,18,7,24,19,5,20,17,3,8,21,23,11,6,4,15)(2,12,22)(9,13,16,14)$ \\
60 & $(1,24,6,7,16)(2,12,22)(3,4)(5,8,14,18,10,17,19,13,20,11)(9,23,21,15)$ \\
61 & $(1,16,9,15,18,24,5,4,19,23,14,17,6,10,11,13,8)(2,12,22)(3,7,20,21)$ \\
62 & $(1,20,14,11,23)(2,12,22)(3,10,21,19,15,17,5,7,8,9)(4,6,24,13)(16,18)$ \\
63 & $(1,8,18,20)(2,12,22)(3,24,23,9,19)(4,5,10,14,21,6,16,17,13,7)(11,15)$ \\
64 & $(1,5,13,18,24,9,15,22,16,21)(2,3,20,6)(4,8,7,14,17,10)(11,19,12)$ \\
65 & $(1,13,17,24,18,16,14,11,6,2,19,12,21,9,3,8,10,7)(5,23,15,22,20)$ \\
66 & $(1,23,3,4,7,9,19,12,14,21,18,20,13,11,5,15,22,8,24,17,16)(2,6)$ \\
67 & $(1,15,22,4,10,24,11,13,21,17,20,23,19,12)(2,5,3,7,18,8,16,9,6)$ \\
68 & $(1,3,10,16,18,4,24,21,11,23,6,2,13,14)(5,19,12,9)(7,17,8,20,15,22)$ \\
69 & $(1,19,12,18,7,11,15,22,10,20,3,24,14,9,13)(2,23,5,6)(4,16,17)$ \\
70 & $(1,6,2,15,22,24)(3,16,11)(4,20,19,12,17,7,21,14,18,10,8)(9,23,13)$ \\
71 & $(1,24,10,17,8,23,6,20,4)(2,3,13,14,22,16,7,5,18)(9,12,11)(15,21)$ \\
72 & $(1,16,10,11,18,2,19,6,8,15,14,22,20,7,13)(3,23,5,17,4,9,12,21)$ \\
73 & $(1,20,10,21,19,5,11,17,7,23,13,9,12,14,22,8,3,15)(2,6,4,18)(16,24)$ \\
74 & $(1,8,19,13,18,2,5,21,6,7,15,9,12)(4,17,10,14,22)(20,24)$ \\
75 & $(1,4,11,21,5,14,22,7,3,19,23,15,18,2,13,17,24,8,6,10)(9,12)(16,20)$ \\
76 & $(1,7,19,15,17,16,8,5)(2,23,3,6,24,4,21,13,11,14,22,10,9,12,18)$ \\
77 & $(1,10,18,2,15,11)(3,5,9,12,17,20,8,13,21,23,19)(4,14,22,24,7,6,16)$ \\
78 & $(1,2,3,18,20,17)(4,15,7,24,8,6,13,5,14,21,12,11,10,22,16,23)(9,19)$ \\
79 & $(1,2,19,18,8,5)(3,17,9,6,23,7,16,15,10,22,20,11,24,4)(12,21)$ \\
80 & $(1,2,6,15,24,7,20,21,12,14)(3,11,16)(4,19,17,18)(5,9)(8,13,23,10,22)$ \\
81 & $(1,2,5,18,7,8,23,24,10,22,4,6,3,21,12)(9,13,15,16,19,11,20,14)$ \\
82 & $(1,2,13,3,14,18,10,22,7,4,5,17,11,8,15,20)(6,19,21,12,9,23,16)$ \\
83 & $(1,2,23,20,9,15,8,3)(4,13,19,14,17,21,12,18,24,16,5,11)(10,22)$ \\
84 & $(1,2,15,4,23,8,19)(3,9)(5,21,12,17,14,11,7,10,22,24,20,18,16,13,6)$ \\ \hline
85 & $(1,24,23)(2,12,22)(3,16,11)(4,18,15)(5,17,10)(6,7,13,20,14,8,9,19,21)$ \\
86 & $(1,20,4,7,10,8,23,6,18,19,17,13,24,9,15,14,5,21)(2,3)(11,12)(16,22)$ \\
87 & $(1,8,15)(2,19,11,12,21,9,3)(4,10)(5,14,13,16,22,20,7,24,18,6,17,23)$ \\
88 & $(1,4,24,17,15,9,19,21,18,5)(2,6,11,12,14,23,13,20,10,7,16,22,8,3)$ \\
89 & $(1,7,20,24,11,12)(2,5,9,6,21,17,3)(4,16,22)(8,19,14,15,18,13)$ \\
90 & $(1,10,24,21,11,12,9,5,18,23,15,17,19)(2,13,4,20,16,22,7,8,6,14,3)$ \\
91 & $(1,24,14,19,9,13,7,4,8,5,17,6)(2,23,3)(10,16,22)(11,12,18,15)$ \\
92 & $(1,16,22,24)(2,15,21,14,6,9,23,19,18,3)(5,11,12,17)(8,13,10,20)$ \\ \hline
93 & $(1,14,17,8,6,23,19,5,21,20,24,7,10,13,9)$ \\
94 & $(3,19,13,18,17,4,7,24,10,23,6,15)(5,14,11,21,8)(16,20)$ \\
95 & $(1,9,18,11,14,21,4,10,15,19,23,5)(3,6)(7,16,8,13,17)$ \\
96 & $(1,18,21,7,20,8,23,13,11)(3,5,9,17,10)(4,24,16)(6,19,15)$ \\
97 & $(1,17,24,20,4,16,7,8,15,5,18,14)(3,13,21,10,19)(9,11)$ \\
98 & $(1,11,18)(3,23,15,13,14,9,21,24,8)(4,20,7)(5,17,16,10,6)$ \\
99 & $(1,21,16,24,4,8,19,6,13)(3,15,23)(5,11,17,20,10)(9,14,18)$ \\ \hline
100 & $(1,6,13,10,18,23,20,8,17,15,24,9,21,5,4)(2,12,22)(3,11,16)$ \\
\end{longtable}
\endgroup

\end{document}